\documentclass[11pt]{article}
\usepackage{xcolor}
\usepackage[margin=1.12in]{geometry}
\usepackage{amsmath,amssymb,amsthm,mathtools}
\usepackage{enumitem}
\usepackage[hidelinks]{hyperref}
\usepackage{cleveref}
\newtheorem{theorem}{Theorem}
\newtheorem{lemma}[theorem]{Lemma}

\newtheorem{conjecture}[theorem]{Conjecture}
\crefname{conjecture}{conjecture}{conjectures}

\crefname{problem}{problem}{problems}
\Crefname{problem}{Problem}{Problems}
\Crefname{conjecture}{Conjecture}{Conjectures}
\theoremstyle{definition}

\theoremstyle{remark}
\newtheorem{remark}[theorem]{Remark}

\newcommand{\F}{\mathbb F}
\newcommand{\E}{\mathbb E}
\newcommand{\1}{\mathbf 1}
\newcommand{\ip}[2]{\left\langle #1,#2\right\rangle}
\newcommand{\norm}[1]{\left\lVert #1\right\rVert}
\newcommand{\codim}{\operatorname{codim}}

\newcommand{\Span}{\operatorname{span}}

\newcommand{\Prob}{\mathrm{Pr}}

\title{Improvements and barriers on the Bogolyubov--Ruzsa theorem}
\author{%
  Kaave Hosseini\thanks{University of Rochester.
  \texttt{kaave.hosseini@rochester.edu}}
  \and
  Zander Kelley\thanks{Simons Institute for the Theory of Computing,
  UC Berkeley. \texttt{zander\_k@berkeley.edu}}
  \and
  Shachar Lovett\thanks{UC San Diego.
  \texttt{slovett@ucsd.edu}}
}

\begin{document}
\date{}
\maketitle

\vspace{-2.2em}
\begin{abstract}
    We show that for any subset $A\subset \F_2^n$ of density $\alpha>0$, there is a subspace $V\subseteq4A$ of codimension $O(\log^3(2/\alpha))$, and a subspace $V\subseteq 8A$ of codimension $O(\log^2(2/\alpha))$. This improves the previous bound of $O(\log^4(1/\alpha))$ due to Sanders (Analysis \& PDE 2012).
    The proof develops a stronger analytic property of almost periods of convolutions in total variation distance.
    We also show that this formulation of almost periodicity cannot give codimension $O(\log(1/\alpha))$ for any fixed number of convolutions, so it cannot by itself prove the polynomial Bogolyubov--Ruzsa conjecture.
\end{abstract}
\section{Introduction}\label{sec:introduction}
We work throughout in the group $\F_2^n$ for simplicity.
A classical argument of Bogolyubov~\cite{Bogolyubov} shows that if $A\subseteq\F_2^n$ has density $\alpha>0$, then the fourfold sumset $4A=A+A+A+A$ contains a subspace of codimension at most $O(\alpha^{-2})$.
On the other hand, if $A$ is itself a subspace then $A+A=A$, so no bound below $\log_2(1/\alpha)$ is possible, no matter how many summands are taken.
The polynomial Bogolyubov--Ruzsa conjecture (Green and Tao~\cite[Section~4]{green2009freiman}) predicts that the lower bound is the truth up to a constant factor.

\begin{conjecture}[Polynomial Bogolyubov--Ruzsa]\label{conjecture:pbr}
There is an integer $k\ge2$ such that, for every $A\subseteq\F_2^n$ of density $\alpha$, the sumset $kA$ contains a subspace $V$ of codimension $O(\log(1/\alpha))$.
\end{conjecture}

A celebrated result of Sanders~\cite{Sanders} shows that $4A$ contains a subspace $V$ of codimension $O(\log^4(1/\alpha))$.
Ko\'sciuszko~\cite[Theorem~15]{Kosciuszko} has recently obtained an improvement for higher order sumsets, showing that for every
fixed integer $j\ge1$, $(4\cdot3^j)A$ contains a subspace of
codimension $O(\log^{3+2^{-j}}(1/\alpha))$.

The main ingredient of these results is the almost-periodicity technique of Croot and Sisask~\cite{CrootSisask}. To describe the approach, we first need to fix some notation.
For a nonempty set $S\subseteq\F_2^n$ of density $\sigma$, write $\varphi_S\coloneqq\1_S/\sigma$ for its normalized indicator function. We use normalized convolution and inner products:
\[
 (f*g)(x)=\E_{y\in\F_2^n}f(y)g(x+y),
 \qquad
 \langle f,g\rangle=\E_{x\in\F_2^n}f(x)g(x).
\]
For $1\le p<\infty$, write $\|f\|_{L_p}=(\E_{x\in\F_2^n}|f(x)|^p)^{1/p}$ and observe that $(\varphi_A*f)(x) = \E_{a\in A}f(x+a)$.
We also write $\tau_v f(x)=f(x+v)$ for translation, and $\varphi_A^{*k}$ for the $k$-fold convolution power of $\varphi_A$.  Sanders~\cite{Sanders}
used the almost-periodicity argument to show that for each fixed function $f:\F_2^n\to[0,1]$ and set $A\subseteq\F_2^n$ of density $\alpha$, there is a subspace $V \le \F_2^n$  of codimension $O(\log^4(1/\alpha))$ satisfying
\begin{equation}\label{eq:intro-sanders-correlation}
| \big\langle f,\tau_v\varphi_A^{*2}\big\rangle
- \big\langle f,\varphi_A^{*2}\big\rangle|< \frac14
 \qquad\forall v\in V.
\end{equation}
For $f=\1_{2A}$, we have $\langle f,\varphi_A^{*2}\rangle=1$, which implies that $2A$ intersects $2A+v$ for every $v\in V$, and hence $V\subseteq4A$.

Another interpretation of \Cref{eq:intro-sanders-correlation} is that the \emph{test function} $f$ fails to distinguish $\varphi_A^{*2}$ from shifts  $\tau_v\varphi_A^{*2}$ for $v \in V$. We prove a stronger result and  show that there is a subspace $V$ \emph{depending only on the set $A$} such that no bounded test function is able to distinguish these distributions; in other words, the total variation distance of the corresponding distributions  is small.\footnote{A probability density is a nonnegative function $p:\F_2^n \to \mathbb{R}_{\ge 0}$ with $\E p=1$. We have $\sup_{0\le f\le1}|\langle f,p-q\rangle|=\frac12\|p-q\|_{L_1}$ for probability densities $p$ and $q$.}

\begin{theorem}[Almost periods of twofold convolutions]\label{thm:twofold-convolution}
Let $A\subseteq\F_2^n$ have density $\alpha$, and let $0<\varepsilon\le1/4$.
There is a subspace $V\le\F_2^n$ of codimension $O(\varepsilon^{-4}\log^3(2/\alpha))$ such that:
\[
 \|\tau_v\varphi_A^{*2}-\varphi_A^{*2}\|_{L_1}<\varepsilon
 \qquad\forall v\in V.
\]
In particular, $V\subseteq4A$.
\end{theorem}

We state and prove the theorem over $\F_2^n$ for simplicity, but the same proof extends to arbitrary finite abelian groups, giving a Bohr set $B$ of rank $d=O(\varepsilon^{-4}\log^3(2/\alpha))$ and radius $\Omega(\varepsilon/d)$ such that
\(
 \|\tau_v\varphi_A^{*2}-\varphi_A^{*2}\|_{L_1}<\varepsilon,
\) $\forall v\in B.$
In particular, $B\subseteq 2A-2A$. Over $\F_p^n$, one obtains a subspace with the same codimension bound, independent of $p$.

 We obtain \Cref{thm:twofold-convolution} by combining the  method of Croot--Sisask and Sanders with an exponential approximation argument of Lee \cite{Lee2017}. 
Then we  show that with more convolutions the codimension goes down from cubic to quadratic dependence on $\log(2/\alpha)$.
\begin{theorem}[Almost periods of fourfold convolutions]\label{thm:fourfold-convolution}
Let $A\subseteq\F_2^n$ have density $\alpha$, and let $0<\varepsilon\le1/4$. There is a subspace $V\le\F_2^n$ of codimension $O(\varepsilon^{-2}\log^2(2/\alpha))$ such that:
\[
 \|\tau_v\varphi_A^{*4}-\varphi_A^{*4}\|_{L_1}<\varepsilon
 \qquad\forall v\in V.
\]
In particular, $V\subseteq8A$.
\end{theorem}
Over $\F_p^n$, the codimension bound is $O(p\varepsilon^{-2}\log^2(2/\alpha))$.
These statements can be viewed as a stronger \emph{analytic} formulation of sumset type statements.
In particular, averaging over $v\in V$ shows that $\varphi_A^{*k}$ is within $\varepsilon$ in $L_1$ of its average $\varphi_V*\varphi_A^{*k}$ over $V$.
It is natural to hope that taking more convolutions would bring the codimension down to $O(\log(1/\alpha))$, which would immediately imply \Cref{conjecture:pbr}.
The barrier below shows that no fixed number of convolutions can do this: there is a set $A$ and a single test $f$ that distinguishes the average $\varphi_W*\varphi_A^{*k}$ from $\varphi_A^{*k}$ for any large enough affine subspace $W$.

\begin{theorem}\label{thm:obstruction}
Fix an integer $k\ge2$ and $0<\varepsilon<1/2$. There are a constant $c=c(k,\varepsilon)>0$ and, for arbitrarily small $\alpha>0$, a set $A\subseteq\F_2^n$ of density $\alpha$ and a  function $f:\F_2^n\to\{0,1\}$ such that
\[
 \big\langle f,\varphi_A^{*k}\big\rangle\ge1-\varepsilon,
 \qquad
 \big\langle f,\varphi_A^{*k}*\varphi_W\big\rangle\le\varepsilon
\]
for every affine subspace $W\subseteq\F_2^n$ with
\(
 \codim W\le c \log^{k/(k-1)}(1/\alpha)
\).
\end{theorem}

In other words, $\tfrac12\|\varphi_A^{*k}-\varphi_W*\varphi_A^{*k}\|_{L_1}\ge1-2\varepsilon$ for every affine  subspace  $W$ of the stated codimension.
Since the same $f$ works against every $W$, taking arbitrary convex combinations of uniform densities on affine subspaces of the stated codimension does not evade the example.
In the proof, $A$ is a product of many copies of a Hamming ball in a small cube, and $f$ is the indicator of a Hamming ball in $\F_2^n$.

\paragraph{Concurrent work.}
In independent work, Fei \cite{fei2026improved} has established similar bounds for two-fold convolutions, implying that if $A$ has density $\alpha$ then $4A$ contains a subspace of codimension $O(\log^3(2/\alpha))$. The proof technique seems different from ours.

\section{Preliminaries}\label{sec:preliminaries}

Throughout, $G=\F_2^n$, and averages over $G$ use the uniform probability
measure. All  logarithms are natural. Convolution and inner products are normalized as in the
introduction. We write
\[
 \norm{f}_{L_{p}}=(\E_x|f(x)|^p)^{1/p},\qquad
 \chi_\gamma(x)=(-1)^{\gamma\cdot x},
\]
and $\widehat f(\gamma)=\ip{f}{\chi_\gamma}$. With this normalization,
\[
 \widehat{f*g}(\gamma)=\widehat f(\gamma)\widehat g(\gamma),\qquad
 \norm{f}_{L_{2}}^2=\sum_{\gamma\in G}|\widehat f(\gamma)|^2,\qquad
 \widehat{\varphi_V}(\gamma)=\1_{V^\perp}(\gamma).
\]
Convolution is self-adjoint: $\ip{f*g}{h}=\ip{f}{g*h}$ for real
functions.
We state a few more tools we use in the proof.
\begin{lemma}[Chang's lemma~\cite{Chang}]\label{lem:chang}
Let $T\subseteq G$
have density $\delta>0$. Then
\[
 \dim\Span\{\gamma\in G:|\widehat{\varphi_{T}}(\gamma)|\ge1/2\}
 \le 8\log(1/\delta).
\]
\end{lemma}


\begin{lemma}[Jensen's inequality (see e.g.~\cite{Rudin1987})]\label{lem:jensen}
Let $X$ be a real-valued random variable with finite support, and let $\psi$ be convex on an interval containing its values. Then
\[
\psi(\E X)\le\E\psi(X).
\]
The inequality is reversed when $\psi$ is concave.
\end{lemma}


\begin{lemma}[{Hoeffding's lemma~\cite{hoeffding1963probability}}]\label{lem:hoeffding}
Let $X$ be a real-valued random variable taking values in an interval $[a,b]$. For every $\lambda\in\mathbb R$,
\[
\E \exp\bigl(\lambda(X-\E X)\bigr)\le \exp\bigl(\lambda^2(b-a)^2/8\bigr).
\]
\end{lemma}
Before proving \Cref{thm:twofold-convolution,thm:fourfold-convolution} we give a reminder of the Croot--Sisask sampling argument. For more details, consult the exposition \cite{lovett2015exposition}.

\subsection{Reminder: the Croot--Sisask sampling argument}\label{sec:cs-reminder}

Let $A \subset G$, and fix a function $g:G\to[0,1]$. Choose $M$ independent uniform points
$a_1,\ldots,a_M$ from $A$, and write $\boldsymbol a=(a_1,\ldots,a_M)$.
For any tuple $\boldsymbol a\in G^M$, let $\varphi_{\boldsymbol a}$ denote its
\emph{empirical probability density}. Explicitly,
\[
\varphi_{\boldsymbol a}(x)
=\frac{|G|}{M}\sum_{i=1}^M\mathbf 1_{\{a_i\}}(x),
\qquad
(\varphi_{\boldsymbol a}*g)(x)
=\frac1M\sum_{i=1}^M g(x+a_i).
\]
The expectation of this empirical average is $(\varphi_A*g)(x)$.
By a standard symmetrization argument followed by Khintchine's inequality, one gets that for every
fixed $x\in G$ and every real $q\ge2$,
\begin{equation}\label{eq:crootsisaskkhintchine}
\left(
\E_{\boldsymbol a}
\left|((\varphi_{\boldsymbol a}-\varphi_A)*g)(x)\right|^q
\right)^{1/q}
\le O\left(\sqrt{\frac{q}{M}}\right).
\end{equation}

Averaging over $x$ and applying Markov's inequality, we see that at
least half of the tuples in ${\boldsymbol a}\in A^M$ satisfy
\[
\|\varphi_{\boldsymbol a}*g-\varphi_A*g\|_{L_{q}}
\le O\left(\sqrt{\frac{q}{M}}\right).
\]
Call these tuples \emph{good}.
The crucial observation is that translating every sample by the same
$t\in G$ translates the empirical average:
\(
\varphi_{\boldsymbol a+t}*g
=\tau_t(\varphi_{\boldsymbol a}*g).
\)
Partition $G^M$ into orbits
\[
\{(a_1+t,\ldots,a_M+t):t\in G\}.
\]
Each orbit has $|G|$ elements, so there are $|G|^{M-1}$ orbits in
the partition. Since at least $|A|^M/2$ tuples are good, one of
these orbits contains at least $\alpha^M|G|/2$ good tuples.
Fix a good tuple $\boldsymbol a_0$ in this orbit and let
\[
T=\{t\in G:\boldsymbol a_0+t\text{ is good}\}.
\]
Then $|T|/|G|\ge\alpha^M/2$, and the triangle inequality gives
\[
\|\tau_t(\varphi_A*g)-\varphi_A*g\|_{L_{q}}
\le O\left(\sqrt{\frac{q}{M}}\right)
\qquad(t\in T).
\]

\section{Twofold convolutions}\label{sec:twofold-convolutions}

We prove \Cref{thm:twofold-convolution} in this section. We start with a proof overview before giving the details.

\paragraph{Proof overview.}
We want to find a subspace $V$ such that for all $v\in V$ the shift
$\tau_v\varphi_A^{*2}$ is close in $L_1$ norm to
$\varphi_A^{*2}$; informally we denote this by
$\tau_v\varphi_A^{*2}\approx_{L_1}\varphi_A^{*2}$.
The Croot--Sisask sampling argument applies to $\varphi_A*g$
for any function $g: \F_2^n \to [0,1]$. Applying it directly with $g=\varphi_A$
would introduce a factor of $1/\alpha$ into the error (since $g$ takes values in $\{0,\frac{1}{\alpha}\}$) so it is not effective.
Instead, we find a probability density $\pi$ such that
(1) $\varphi_A^{*2}\approx_{L_1}\varphi_A*\pi$ and
(2) $\tau_v\pi\approx_{L_1}\pi$ for all $v\in V$, which then implies $\tau_v \varphi_A^{*2} \approx_{L_1} \tau_v (\varphi_A*\pi)\approx_{L_1}\varphi_A*\pi \approx_{L_1} \varphi_A^{*2}$.

As a first attempt, note that taking $\pi=\varphi_A$ would give (1) directly, but does not in
general give (2) for a subspace of small codimension, say when $A$ is a random set.
Instead, we take $\pi$ of the form
\[
\pi\propto \exp\bigl(\lambda(\varphi_A*g)\bigr)
\qquad\text{for some }g:G\to[0,1]\text{ and constant }\lambda>0.
\]
Observe that $\log \pi$ is, up to an additive
constant, equal to $\lambda(\varphi_A*g)$.
Since $g$ is bounded, we can approximate $\log \pi$ by sampling
from $A$, as in the Croot--Sisask argument, and then exponentiate
the samples to approximate $\pi$. Next, we give a few more details on how we find $g$.

To obtain (1), for a fixed $\lambda>0$, we choose $g$ to maximize $\langle \varphi_A,\log \pi\rangle =\E_{a\in A}\log \pi(a)$ and show that it implies the first equality in the following chain
\[\frac12\|\varphi_A^{*2}-\varphi_A*\pi\|_{L_1}
=\langle\varphi_A^{*2}-\varphi_A*\pi,g\rangle= \langle\varphi_A-\pi,\varphi_A*g\rangle\leq \frac1\lambda\bigl(\E_{a\in A}\log \pi(a)\bigr)\]
Indeed, we show if some test function $f:G\to[0,1]$
has a larger value of $\langle\varphi_A^{*2}-\varphi_A*\pi,f\rangle$
than $g$, then moving $g$ toward $f$ increases the objective. 
By Jensen's inequality,
$\E_{a\in A}\log \pi(a)\leq \log(1/\alpha)$. Taking
$\lambda=O(\log(2/\alpha))$  gives (1) with constant error. The details are given in \Cref{sec:exp_approximation}.

To obtain (2), we   take $M=O(\lambda^2)$ samples to approximate $\varphi_A*g$ and  exponentiate it to get an approximation of $\pi$. Hoeffding's lemma gives an
exponential-moment bound of $\exp(O(\lambda^2/M))$, which gives
a sufficiently small constant error.
The orbit count from
\Cref{sec:cs-reminder} gives a set $T$ of $L_1$ almost periods
of $\pi$ with density at least $\alpha^M/2$ and 
then we turn almost periods
into a subspace of codimension $O(\log(2/\alpha^{M}))=O(\log^3(2/\alpha))$.
The details are given in \Cref{sec:exponential-sampling}.
 
 \subsection{An exponential approximation lemma}\label{sec:exp_approximation}
The following lemma shows maximizing $\langle\varphi_A,\log\pi\rangle$  gives the desired choice of $g$ as discussed in the proof overview.
We state the lemma more generally for optimizing over any compact convex family of functions, and with respect to any probability density $\varphi$.  It is a variant of the exponential
approximation argument of Lee~\cite[Section~2.1]{Lee2017}. 
\begin{lemma}\label{lem:exponential-approximation}
Let $\varphi$ be a probability density on $G$, and let
$\mathcal H$ be a nonempty compact convex set of real-valued
functions on $G$.
Among all probability densities of the form
$\pi= e^h/\E e^h$ with $h\in\mathcal H$, choose one
maximizing $\langle\varphi,\log\pi\rangle$ and let $h$
be the corresponding function in $\mathcal H$. Then
\[
\sup_{h'\in\mathcal H}\langle\varphi-\pi,h'\rangle
=\langle\varphi-\pi,h\rangle
\le\E\varphi\log\varphi,
\]
where $0\log0\coloneqq0$.
\end{lemma}

\begin{proof}
A maximizer exists by compactness and continuity. Define $F(h)\coloneqq\log \E e^h$.
Since
\(
\langle\varphi,\log\pi\rangle
=\langle\varphi,h\rangle-F(h),
\)
our choice of $h$ maximizes
$\langle\varphi,h\rangle-F(h)$ over $\mathcal H$.
We next compute the derivative of $F$.
For any function $f:G\to\mathbb R$,
\begin{align*}
\left.\frac{d}{dt}F(h+tf)\right|_{t=0}
&=\left.\frac{d}{dt}\log\E e^{h+tf}\right|_{t=0}\\
&=\left.\frac{\E fe^{h+tf}}{\E e^{h+tf}}\right|_{t=0}\\
&=\frac{\E fe^h}{\E e^h}\\
&=\langle\pi,f\rangle.
\end{align*}
Consequently,
\[
\left.\frac{d}{dt}
\bigl(\langle\varphi,h+tf\rangle-F(h+tf)\bigr)
\right|_{t=0}
=\langle\varphi-\pi,f\rangle.
\]
For every $h'\in\mathcal H$, convexity implies that
$h+t(h'-h)\in\mathcal H$ for $0\le t\le1$.
Since $h$ is a maximizer, the derivative in the direction
$h'-h$ is nonpositive. Thus
\[
\langle\varphi-\pi,h'-h\rangle\le0.
\]
It follows that
\[
\sup_{h'\in\mathcal H}\langle\varphi-\pi,h'\rangle
=\langle\varphi-\pi,h\rangle.
\]

Next we show the upper bound on the supremum.
Since $\log\pi$ and $h$ differ by an additive constant and
$\E(\varphi-\pi)=0$ since both $\varphi,\pi$ are density functions, we have
\[
\langle\varphi-\pi,h\rangle
=\E\varphi\log\pi-\E\pi\log\pi.
\]
Jensen's inequality gives $\E\pi\log\pi\ge0$.
To bound the first term, use $\log z\le z-1$ for $z>0$
to obtain
\begin{align*}
\E\varphi\log\pi-\E\varphi\log\varphi
&=\frac1{|G|}\sum_{x:\varphi(x)>0}
\varphi(x)\log\frac{\pi(x)}{\varphi(x)}\\
&\le\frac1{|G|}\sum_{x:\varphi(x)>0}
(\pi(x)-\varphi(x))\le0,
\end{align*}
where the last inequality follows from
$\E\varphi=\E\pi=1$ and $\pi\ge0$.
\end{proof}

\subsection{Exponential Croot--Sisask sampling}\label{sec:exponential-sampling}
We develop a variant of the Croot--Sisask sampling argument adapted to exponential functions. Below, given a tuple $a=(a_1,\ldots,a_M) \in G^M$ and $t \in G$ we denote their shift by $a+t=(a_1+t,\ldots,a_M+t)$. 

\begin{lemma}\label{lem:exponential-almost-periods}
Let $\{h_a\}_{a\in G^M}$ be a family of real-valued functions
on $G$ satisfying
\[
h_{a+t}=\tau_t h_a
\qquad\forall a\in G^M,\ t\in G.
\]
Let $A\subseteq G$ have density $\alpha>0$, and choose
$\boldsymbol a$ uniformly from $A^M$. Define
\(
h\coloneqq\mathop{\E}\limits_{\boldsymbol a\in A^M}h_{\boldsymbol a},
\) and \(
\pi\coloneqq\frac{e^h}{\E e^h}.
\)
Suppose that for some $\eta>0$:
\[
\mathop{\E}\limits_{\boldsymbol a\in A^M}
\exp\bigl(h_{\boldsymbol a}(x)-h(x)\bigr)
<1+\eta^2 \qquad \forall x\in G.
\]
Then there is a subspace $V\le G$ of codimension at most
$8\log(2/\alpha^M)$ such that
\[
\|\tau_v\pi-\pi\|_{L_1}<12\eta
\qquad\forall v\in V.
\]
\end{lemma}
\begin{proof}
Define 
\[
f\coloneqq\frac{e^{h/2}}{(\E e^h)^{1/2}},
\qquad
f_{\boldsymbol a}\coloneqq
\frac{e^{h_{\boldsymbol a}/2}}{(\E e^h)^{1/2}},
\qquad
\Delta_{\boldsymbol a}\coloneqq h_{\boldsymbol a}-h.
\]
Observe that $f^2=\pi$ and $\|f\|_{L_2}=1$.
Since $\E_{\boldsymbol a}\Delta_{\boldsymbol a}(x)=0$,
Jensen's inequality gives
\begin{align*}
\E_{\boldsymbol a}
\bigl(\exp(\Delta_{\boldsymbol a}(x)/2)-1\bigr)^2
&\le\E_{\boldsymbol a}\exp(\Delta_{\boldsymbol a}(x))-1
<\eta^2.
\end{align*}
Averaging over $x$, we obtain
\[
\E_{\boldsymbol a}\|f_{\boldsymbol a}-f\|_{L_2}^2
=\E_x \left[ f(x)^2 \; \E_{\boldsymbol a}
\bigl(\exp(\Delta_{\boldsymbol a}(x)/2)-1\bigr)^2 \right]
<\eta^2.
\]
Call a tuple $\boldsymbol a\in A^M$ \emph{good} if
$\|f_{\boldsymbol a}-f\|_{L_2}<\sqrt{2} \eta$.
By Markov's inequality, more than half of the tuples are good.
Next we argue as in  \Cref{sec:cs-reminder}. 
Partition $G^M$ into orbits
of the form
\[
\{(a_1+t,\ldots,a_M+t):t\in G\}.
\]
Each orbit has $|G|$ elements, so there are $|G|^{M-1}$
orbits. Since more than $|A|^M/2$ tuples are good,
some orbit contains at least
\[
\frac{|A|^M}{2|G|^{M-1}}=\frac{\alpha^M|G|}{2}
\]
good tuples. Fix a good tuple $\boldsymbol a_0$ in this
orbit and define
\[
T\coloneqq\{t\in G:\boldsymbol a_0+t\text{ is good}\}.
\]
Then $T$ has density at least $\alpha^M/2$.
For every $t\in T$, both $\boldsymbol a_0$ and
$\boldsymbol a_0+t$ are good. Using
$f_{\boldsymbol a_0+t}=\tau_t f_{\boldsymbol a_0}$
and the triangle inequality, we obtain
\begin{align*}
\|\tau_t f-f\|_{L_2}
&\le
\|\tau_t f-\tau_t f_{\boldsymbol a_0}\|_{L_2}
+\|\tau_t f_{\boldsymbol a_0}-f\|_{L_2}\\
&=
\|f-f_{\boldsymbol a_0}\|_{L_2}
+\|f_{\boldsymbol a_0+t}-f\|_{L_2}\\
&<2\sqrt{2}\eta.
\end{align*}
 
Let
\[
\Gamma\coloneqq\{\gamma\in G:
|\widehat{\varphi_T}(\gamma)|\ge1/2\},
\qquad
V\coloneqq(\Span\Gamma)^\perp.
\]
By Chang's lemma, $\codim V\le8\log(2/\alpha^M)$.
For every $t\in G$, we have
$\widehat{\tau_tf}(\gamma)=\chi_\gamma(t)\widehat f(\gamma)$.
Thus, by Parseval,
\[
\|\tau_tf-f\|_{L_2}^2
=\sum_{\gamma\in G}
|\chi_\gamma(t)-1|^2|\widehat f(\gamma)|^2
=4\sum_{\gamma:\chi_\gamma(t)=-1}|\widehat f(\gamma)|^2.
\]
For every $\gamma\notin\Gamma$, we have
$|\widehat{\varphi_T}(\gamma)|<1/2$, which implies
$\Prob_{t\in T}[\chi_\gamma(t)=-1]\ge1/4$.
Hence, averaging over $t\in T$, we obtain
\[
\E_{t\in T}\|\tau_tf-f\|_{L_2}^2
=4\sum_{\gamma\in G}|\widehat f(\gamma)|^2
\Prob_{t\in T}[\chi_\gamma(t)=-1]
\ge\sum_{\gamma\notin\Gamma}|\widehat f(\gamma)|^2.
\]
On the other hand, since $\chi_\gamma(v)=1$ for every
$v\in V$ and $\gamma\in\Gamma$, we have
\begin{align*}
\|\tau_vf-f\|_{L_2}^2
&\le4\sum_{\gamma\notin\Gamma}|\widehat f(\gamma)|^2\\
&\le4\E_{t\in T}\|\tau_tf-f\|_{L_2}^2
<32\eta^2.
\end{align*}
Finally, by Cauchy--Schwarz,
\begin{align*}
\|\tau_v\pi-\pi\|_{L_1}
&=\|(\tau_vf-f)(\tau_vf+f)\|_{L_1}\\
&\le\|\tau_vf-f\|_{L_2}\|\tau_vf+f\|_{L_2}\\
&\le2\|\tau_vf-f\|_{L_2}
<12\eta.
\end{align*}
\end{proof}
 \subsection{Proof of \texorpdfstring{\Cref{thm:twofold-convolution}}{the twofold convolution theorem}}

\medskip
\noindent\textbf{Step 1. Construct an approximating density.}
Choose
\(
\lambda\coloneqq\frac{8\log(2/\alpha)}{\varepsilon}.
\)
Apply \Cref{lem:exponential-approximation} with
$\varphi=\varphi_A$ and
$\mathcal H=\{\lambda(\varphi_A*f):f:G\to[0,1]\}$.
This gives a function $g:G\to[0,1]$ and a probability density
\[
\pi\coloneqq\frac{\exp\bigl(\lambda(\varphi_A*g)\bigr)}{\E \exp\bigl(\lambda(\varphi_A*g)\bigr)}
\]
such that for all $f:G \to [0,1]$:
\[
\langle\varphi_A-\pi,\lambda(\varphi_A*f)\rangle
\le\E\varphi_A\log\varphi_A
=\log(1/\alpha).
\]
Dividing by $\lambda$ and using self-adjointness of
convolution, we obtain 
\begin{align}
\|\varphi_A^{*2}-\varphi_A*\pi\|_{L_1}
&=2\sup_{f:G \to [0,1]}
\langle\varphi_A^{*2}-\varphi_A*\pi,f\rangle\notag\\
&=2\sup_{f:G \to [0,1]}
\langle\varphi_A-\pi,\varphi_A*f\rangle\notag\\
&\le\frac{2\log(1/\alpha)}{\lambda}
\le\frac{\varepsilon}{4}.
\label{eq:model-approximation-two}
\end{align}

\medskip

\medskip
\noindent\textbf{Step 2. Find a subspace of $L_1$ almost periods.}
Set $M\coloneqq\lceil1024\lambda^2/\varepsilon^2\rceil$.
For uniform $\boldsymbol a\in A^M$, put
\[
h\coloneqq\lambda(\varphi_A*g),
\qquad
h_{\boldsymbol a}\coloneqq\lambda(\varphi_{\boldsymbol a}*g)
\]
and we have
$\E_{\boldsymbol a}h_{\boldsymbol a}=h$, and
$h_{\boldsymbol a+t}=\tau_t h_{\boldsymbol a}$ for all $t\in G$.
By independence and Hoeffding's lemma, for every $x\in G$,
\[
\E_{\boldsymbol a}\exp\bigl(2(h_{\boldsymbol a}(x)-h(x))\bigr)
\le \exp(\lambda^2/(2M))<1+(\varepsilon/32)^2.
\]
Applying \Cref{lem:exponential-almost-periods} with
$\eta=\varepsilon/32$ gives a subspace $V\le G$ with
\[
\codim V\le8\bigl(\log2+M\log(1/\alpha)\bigr)
=O(\varepsilon^{-4}\log^3(2/\alpha)).
\]
Here we used $M=O(\varepsilon^{-4}\log^2(2/\alpha))$.
Moreover, for every $v\in V$,
\begin{equation}\label{eq:V-periods}
\|\tau_v\pi-\pi\|_{L_1}<\frac{\varepsilon}{2}.
\end{equation}
The triangle inequality and contraction of $L_1$ under
convolution by a probability density give
\begin{align}
\|\tau_v\varphi_A^{*2}-\varphi_A^{*2}\|_{L_1}
&\le
\|\tau_v\varphi_A^{*2}-\tau_v(\varphi_A*\pi)\|_{L_1}
\notag
+\|\tau_v(\varphi_A*\pi)-\varphi_A*\pi\|_{L_1}
\notag
+\|\varphi_A*\pi-\varphi_A^{*2}\|_{L_1}
\notag\\
&\le2\|\varphi_A^{*2}-\varphi_A*\pi\|_{L_1}
+\|\tau_v\pi-\pi\|_{L_1}\notag\\
&<\frac{\varepsilon}{2}+\frac{\varepsilon}{2}
=\varepsilon,
\label{eq:L1-target}
\end{align}
where the last inequality follows from
\Cref{eq:model-approximation-two,eq:V-periods}. 
Because $\varphi_A^{*2}$ is a probability density supported on $2A$,
this implies that $2A$ meets $2A+v$ for every $v\in V$.
Hence $V\subseteq4A$.

\section{Fourfold convolutions}\label{sec:fourfold-convolutions}

As in the proof for twofold convolutions, we use \Cref{lem:exponential-approximation} to obtain a probability density
$\pi\propto \exp\bigl(\lambda(\varphi_A^{*3}*g)\bigr)$ for some
$g:G\to[0,1]$.
The improvement comes from how we approximate
$\varphi_A^{*3}*g$ by sampling.
Take three independent batches $\boldsymbol a,\boldsymbol b,\boldsymbol c$,
each consisting of $M$ uniform points from $A$, with empirical probability densities
$\varphi_{\boldsymbol a},\varphi_{\boldsymbol b},\varphi_{\boldsymbol c}$.
It would be natural to try  to approximate $\varphi_A^{*3}*g$ by
$\varphi_{\boldsymbol a}*\varphi_{\boldsymbol b}*\varphi_{\boldsymbol c}*g$,
but the sampling error
\(
\varphi_{\boldsymbol a}*\varphi_{\boldsymbol b}*\varphi_{\boldsymbol c}*g-\varphi_A^{*3}*g
\)
contains \emph{linear} terms such as
$(\varphi_{\boldsymbol a}-\varphi_A)*\varphi_A^{*2}*g$, for which the
Croot--Sisask estimate only gives a bound of $O(\sqrt{q/M})$ in the
$L_q$ norm over the samples, so we do not gain anything compared to working with $\varphi_A*g$.
Instead, we work with the  estimator
\[
\frac12\left(
\varphi_A^{*2}*(\varphi_{\boldsymbol a}+\varphi_{\boldsymbol b}+\varphi_{\boldsymbol c})
-\varphi_{\boldsymbol a}*\varphi_{\boldsymbol b}*\varphi_{\boldsymbol c}
\right)*g.
\]
This  also has expectation $\varphi_A^{*3}*g$ and behaves well under
 translation, but all
linear terms in the sampling error cancel (see \Cref{eq:sample-error-identity}).
This allows us to reduce the number of samples
from $O(\lambda^2/\varepsilon^2)$ to $O(\lambda/\varepsilon)$.

\subsection{Analyzing the sampler}
The error of the estimator above consists of terms of the form
\[
(\varphi_{\boldsymbol a}-\varphi_A)*
(\varphi_{\boldsymbol b}-\varphi_A)*\psi,
\]
for some $\psi:G\to[0,1]$.
We first bound the exponential moments of such terms  using
Hoeffding's lemma.  
For comparison, for terms of the  form $(\varphi_{\boldsymbol a}-\varphi_A)
*\psi$,
Hoeffding's lemma gives
\[
\E_{\boldsymbol a}
\exp\left(\lambda((\varphi_{\boldsymbol a}-\varphi_A)
*\psi)(x)\right)
\le\exp(\lambda^2/(8M)).
\]

\begin{lemma}\label{lem:double-sampling}
Let $\psi:G\to[0,1]$, and let $\boldsymbol a,\boldsymbol b$
be two independent uniform tuples from $A^M$.
For every fixed $x\in G$ and every $\lambda\in\mathbb R$
with $|\lambda|\le M/2$,
\[
\E_{\boldsymbol a,\boldsymbol b}
\exp\left(\lambda((\varphi_{\boldsymbol a}-\varphi_A)*
(\varphi_{\boldsymbol b}-\varphi_A)*\psi)(x)\right)
\le \exp(3\lambda^2/M^2).
\]
\end{lemma}

 \begin{proof}[Proof of \Cref{lem:double-sampling}]
Define
\[
\Delta_{\boldsymbol a}
\coloneqq(\varphi_{\boldsymbol a}-\varphi_A)*\psi,
\qquad
\Delta_{\boldsymbol a,\boldsymbol b}
\coloneqq(\varphi_{\boldsymbol b}-\varphi_A)*
\Delta_{\boldsymbol a}.
\]
For each fixed $x\in G$ and $\boldsymbol a\in A^M$, we have
\[
\Delta_{\boldsymbol a,\boldsymbol b}(x)
=\frac1M\sum_{j=1}^M
\left(\Delta_{\boldsymbol a}(x+b_j)
-\E_{b\in A}\Delta_{\boldsymbol a}(x+b)\right).
\]
Since $|\Delta_{\boldsymbol a}|\le1$ and $|\lambda|\le M/2$,
we can use the inequality $e^z\le1+z+z^2$ for $|z|\le1$.
By independence of the $b_j$, we obtain
\begin{align*}
\E_{\boldsymbol b}\exp(\lambda\Delta_{\boldsymbol a,\boldsymbol b}(x))
&\le\left(1+\frac{\lambda^2}{M^2}
\E_{b\in A}\Delta_{\boldsymbol a}(x+b)^2\right)^M\\
&\le\exp\left(\frac{\lambda^2}{M}
\E_{b\in A}\Delta_{\boldsymbol a}(x+b)^2\right)\\
&\le\E_{b\in A}
\exp\left(\frac{\lambda^2}{M}
\Delta_{\boldsymbol a}(x+b)^2\right),
\end{align*}
where the first inequality uses
$\operatorname{Var}_{b\in A}(\Delta_{\boldsymbol a}(x+b))
\le\E_{b\in A}\Delta_{\boldsymbol a}(x+b)^2$,
and the last inequality follows from Jensen's inequality.

For each fixed $y\in G$, the value $\Delta_{\boldsymbol a}(y)$
is the difference between the average of $M$ independent
$[0,1]$-valued random variables and its expectation.
By Hoeffding's lemma,
$\E_{\boldsymbol a}\exp(\lambda\Delta_{\boldsymbol a}(y))
\le\exp(\lambda^2/(8M))$.
Applying Markov's inequality with $\lambda=4Mu$ to both
$\Delta_{\boldsymbol a}(y)$ and $-\Delta_{\boldsymbol a}(y)$
gives, for every $u\ge0$,
\[
\Prob_{\boldsymbol a}[|\Delta_{\boldsymbol a}(y)|\ge u]
\le2\exp(-2Mu^2).
\]
Taking $u=\sqrt{j/M}$, we obtain
\[
\Prob_{\boldsymbol a}[M\Delta_{\boldsymbol a}(y)^2\ge j]
\le2e^{-2j}.
\]
Hence
\begin{align*}
\E_{\boldsymbol a}\exp(M\Delta_{\boldsymbol a}(y)^2)
&\le\sum_{j=0}^{\infty}e^{j+1}
\Prob_{\boldsymbol a}[M\Delta_{\boldsymbol a}(y)^2\ge j]\\
&\le2e\sum_{j=0}^{\infty}e^{-j}
=\frac{2e}{1-e^{-1}}<e^3.
\end{align*}
Since $\lambda^2/M^2\le1$, Jensen's inequality gives
\[
\E_{\boldsymbol a}
\exp\left(\frac{\lambda^2}{M}\Delta_{\boldsymbol a}(y)^2\right)
\le
\left(\E_{\boldsymbol a}
\exp(M\Delta_{\boldsymbol a}(y)^2)\right)^{\lambda^2/M^2}
\le \exp(3\lambda^2/M^2).
\]
Combining the above inequalities, we obtain
\[
\E_{\boldsymbol a,\boldsymbol b}
\exp(\lambda\Delta_{\boldsymbol a,\boldsymbol b}(x))
\le\E_{b\in A}\E_{\boldsymbol a}
\exp\left(\frac{\lambda^2}{M}\Delta_{\boldsymbol a}(x+b)^2\right)
\le \exp(3\lambda^2/M^2).
\]
\end{proof}
 Then we apply the lemma above to our sampler.
\begin{lemma}\label{lem:corrected-sampling}
Fix $g:G\to[0,1]$, and put $h\coloneqq\varphi_A^{*3}*g$.
Take three independent uniform tuples
$\boldsymbol a,\boldsymbol b,\boldsymbol c\in A^M$ and define
\begin{equation}\label{eq:corrected-sample}
h_{\boldsymbol a,\boldsymbol b,\boldsymbol c}
\coloneqq\frac12\left(
\varphi_A^{*2}*(\varphi_{\boldsymbol a}
+\varphi_{\boldsymbol b}+\varphi_{\boldsymbol c})
-\varphi_{\boldsymbol a}*\varphi_{\boldsymbol b}
*\varphi_{\boldsymbol c}
\right)*g.
\end{equation}
For every fixed $x\in G$, we have
$\E_{\boldsymbol a,\boldsymbol b,\boldsymbol c}
h_{\boldsymbol a,\boldsymbol b,\boldsymbol c}(x)=h(x)$,
and for every $\lambda\in\mathbb R$ with $|\lambda|\le M/3$,
\begin{equation}\label{eq:sample-exponential-moments}
\E_{\boldsymbol a,\boldsymbol b,\boldsymbol c}
\exp\bigl(\lambda(h_{\boldsymbol a,\boldsymbol b,\boldsymbol c}(x)-h(x))\bigr)
\le \exp(7\lambda^2/M^2).
\end{equation}
The same definition applies to all
$(\boldsymbol a,\boldsymbol b,\boldsymbol c)\in G^{3M}$
and satisfies
$h_{\boldsymbol a+t,\boldsymbol b+t,\boldsymbol c+t}
=\tau_th_{\boldsymbol a,\boldsymbol b,\boldsymbol c}$
for every $t\in G$.
\end{lemma}

\begin{proof}
Independence of the batches gives the identity for the expectation.
Expanding each empirical density as $\varphi_A$ plus its sampling
error shows that all linear error terms cancel, leaving
\begin{align}
h_{\boldsymbol a,\boldsymbol b,\boldsymbol c}-h
=-\frac12\Bigl[{}
&(\varphi_{\boldsymbol a}-\varphi_A)*
(\varphi_{\boldsymbol b}-\varphi_A)*
(\varphi_{\boldsymbol c}*g)\notag\\
&+(\varphi_{\boldsymbol a}-\varphi_A)*
(\varphi_{\boldsymbol c}-\varphi_A)*
(\varphi_A*g)\notag\\
&+(\varphi_{\boldsymbol b}-\varphi_A)*
(\varphi_{\boldsymbol c}-\varphi_A)*
(\varphi_A*g)
\Bigr].
\label{eq:sample-error-identity}
\end{align}
For fixed $x$, let $X_1,X_2,X_3$ be the three terms inside
the brackets evaluated at $x$.
For the first term, fix the third batch and apply
\Cref{lem:double-sampling} with $\psi=\varphi_{\boldsymbol c}*g$,
which takes values in $[0,1]$. Averaging over the third batch
preserves the bound. Apply the same lemma to the second
and third terms with $\psi=\varphi_A*g$.
By Jensen's inequality,
\begin{align*}
\E_{\boldsymbol a,\boldsymbol b,\boldsymbol c}
\exp\bigl(\lambda(h_{\boldsymbol a,\boldsymbol b,\boldsymbol c}(x)-h(x))\bigr)
&=\E_{\boldsymbol a,\boldsymbol b,\boldsymbol c}
\exp\bigl(-\lambda(X_1+X_2+X_3)/2\bigr)\\
&\le\frac13\sum_{i=1}^3
\E_{\boldsymbol a,\boldsymbol b,\boldsymbol c}
\exp(-3\lambda X_i/2)\\
&\le \exp(27\lambda^2/(4M^2))\le \exp(7\lambda^2/M^2),
\end{align*}
where the second inequality holds since $3|\lambda|/2\le M/2$.

Finally, translating every sample point by $t$ translates each
empirical density by $t$. Each linear term in
\Cref{eq:corrected-sample} is translated by $t$, and the cubic
term is translated by $3t=t$ because $G=\F_2^n$.
Thus $h_{\boldsymbol a+t,\boldsymbol b+t,\boldsymbol c+t}
=\tau_th_{\boldsymbol a,\boldsymbol b,\boldsymbol c}$.\footnote{
In $\F_p^n$ the cancellation can be arranged differently: take
three families of $p$ batches $\boldsymbol a_{i,r}$ indexed by
$i\in\{1,2,3\}$ and $r\in\F_p$, translate the batch with index
$r$ by $rt$, and average the products
$\varphi_{\boldsymbol a_{i,r}}*
\varphi_{\boldsymbol a_{j,1-r}}*\varphi_A*g$ and
$\varphi_{\boldsymbol a_{1,r}}*
\varphi_{\boldsymbol a_{2,s}}*
\varphi_{\boldsymbol a_{3,1-r-s}}*g$
over the indices.
The sum of the three pair averages minus twice the triple average
is unbiased, has no first-order error, and is translated by exactly
$t$. With routine changes elsewhere, the proof gives codimension
$O(p\varepsilon^{-2}\log^2(2/\alpha))$ in $\F_p^n$.}
\end{proof}

\subsection{Proof of \texorpdfstring{\Cref{thm:fourfold-convolution}}{the fourfold convolution theorem}}

\medskip

\noindent\textbf{Step 1. Construct an approximating density.}
Set $\lambda\coloneqq 8\log(2/\alpha)/\varepsilon$.
Apply \Cref{lem:exponential-approximation} with $\varphi=\varphi_A$
and $\mathcal H=\{\lambda(\varphi_A^{*3}*f):f:G\to[0,1]\}$.
This gives a function $g:G\to[0,1]$ and, with
\[
h\coloneqq\varphi_A^{*3}*g,
\qquad
\pi\coloneqq\frac{e^{\lambda h}}{\E e^{\lambda h}},
\]
a probability density $\pi$ such that, by self-adjointness of convolution,
\begin{align}
\|\varphi_A^{*4}-\varphi_A^{*3}*\pi\|_{L_1}
&=2\sup_{0\le f\le1}
\langle\varphi_A-\pi,\varphi_A^{*3}*f\rangle\notag\\
&\le\frac{2\E\varphi_A\log\varphi_A}{\lambda}
=\frac{2\log(1/\alpha)}{\lambda}
\le\frac{\varepsilon}{4}.
\label{eq:model-approximation}
\end{align}

\medskip
\medskip
\noindent\textbf{Step 2. Find a subspace of $L_1$ almost periods.}
Set
\(
M\coloneqq\left\lceil\frac{256\lambda}{\varepsilon}\right\rceil.
\)
Take three independent uniform tuples
$\boldsymbol a,\boldsymbol b,\boldsymbol c\in A^M$ and use the
estimator $h_{\boldsymbol a,\boldsymbol b,\boldsymbol c}$ from
\Cref{lem:corrected-sampling}. By that lemma,
$\E_{\boldsymbol a,\boldsymbol b,\boldsymbol c}
 h_{\boldsymbol a,\boldsymbol b,\boldsymbol c}=h$ and
$h_{\boldsymbol a+t,\boldsymbol b+t,\boldsymbol c+t}
=\tau_t h_{\boldsymbol a,\boldsymbol b,\boldsymbol c}$.
Since $M\ge6\lambda$, \Cref{eq:sample-exponential-moments} gives,
for every $x\in G$,
\[
\E_{\boldsymbol a,\boldsymbol b,\boldsymbol c}
\exp\bigl(2\lambda(h_{\boldsymbol a,\boldsymbol b,\boldsymbol c}(x)-h(x))\bigr)
\le \exp(28\lambda^2/M^2)<1+(\varepsilon/32)^2.
\]
Applying \Cref{lem:exponential-almost-periods} to $\lambda h$
with estimators $\lambda h_{\boldsymbol a,\boldsymbol b,\boldsymbol c}$
indexed by tuples in $G^{3M}$ and with $\eta=\varepsilon/32$,
we obtain a subspace $V\le G$ such that
\[
\codim V\le8\bigl(\log2+3M\log(1/\alpha)\bigr)
=O(\varepsilon^{-2}\log^2(2/\alpha)),
\]
and $\|\tau_v\pi-\pi\|_{L_1}<\varepsilon/2$ for every $v\in V$.
Here we used $M=O(\varepsilon^{-2}\log(2/\alpha))$.
Finally, contraction under convolution and
\Cref{eq:model-approximation} imply
\begin{align*}
\|\tau_v\varphi_A^{*4}-\varphi_A^{*4}\|_{L_1}
&\le2\|\varphi_A^{*4}-\varphi_A^{*3}*\pi\|_{L_1}
+\|\tau_v\pi-\pi\|_{L_1}\\
&<\frac{\varepsilon}{2}+\frac{\varepsilon}{2}
=\varepsilon.
\end{align*}
Since $\varphi_A^{*4}$ is a probability density supported on $4A$,
this implies that $4A$ meets $4A+v$ for every $v\in V$.
Hence $V\subseteq8A$.

\begin{remark}
The main benefit of moving from two-fold to four-fold convolutions was reducing the sample size from $O(\log^2(2/\alpha))$ to $O(\log(2/\alpha))$. As far as we can tell, taking more convolutions does not seem to improve the sample size, and hence does not yield improved parameters using our current proof technique.
\end{remark}

\section{Limitations of almost periodicity}\label{sec:obstruction-proof}
We prove \Cref{thm:obstruction} by constructing a set $A$ and a single test based on Hamming weight that distinguishes $\varphi_A^{*k}$ from $\varphi_A^{*k}*\varphi_{W}$ for every affine subspace $W$ of sufficiently small codimension.

\paragraph{The set $A$.}
Fix $k\ge2$ and $0<\varepsilon<1/2$. Let $m\ge3$ be odd
and let $t\ge1$ be an integer to be chosen later.
Set
\[
B\coloneqq\{x\in\F_2^m:|x|<m/2\},
\qquad
A\coloneqq B^t\subseteq\F_2^n,
\]
where $|x|$ denotes Hamming weight and $n=mt$.
Since $m$ is odd, $B$ has density $1/2$, so $A$ has
density $\alpha=2^{-t}$.
We will eventually take $t=\Theta_{k,\varepsilon}(m^{k-1})$.

To estimate the mean and variance of the Hamming weight under
$\varphi_A^{*k}$, we first compute the bias of a single coordinate
and the correlations between pairs of coordinates in $B$.
For distinct $i,j\in[m]$,
\begin{equation}
  \E_{x\in B}(-1)^{x_i+x_j}=0.
  \label{eq:pair-zero}
\end{equation}
Indeed, complementation exchanges $B$ with its complement and
preserves $(-1)^{x_i+x_j}$, so its average over $B$ equals
its average over the whole cube, which is zero.
By symmetry, every coordinate of $B$ has the same bias, which
we denote by $b$:
\[
b\coloneqq\E_{x\in B}(-1)^{x_i}.
\]
To compute $b$, pair points that differ only in the first coordinate.
Pairs with both points in $B$ cancel, leaving only points with
first coordinate zero and Hamming weight $(m-1)/2$ in the
remaining coordinates. Thus, by Stirling's formula,
\begin{equation}\label{eq:bias-lower}
b=2^{-(m-1)}\binom{m-1}{(m-1)/2}
=\Theta(m^{-1/2}).
\end{equation}
We now choose
\[
t\coloneqq\left\lceil\frac{8}{\varepsilon m b^{2k}}\right\rceil.
\]
Since $n=mt$, this ensures that $nb^{2k}\ge8/\varepsilon$.
 \paragraph{The test function $f$.}
Our test is the indicator of a Hamming ball:
\begin{equation}
  f(x)\coloneqq \1_{\{|x|\le n/2-nb^k/4\}}.
  \label{eq:threshold-test}
\end{equation}

 We first estimate the mean and variance of $|x|$ for $x\sim\varphi_A^{*k}$, namely $x$ drawn according to the density $\varphi_A^{*k}$ .
\begin{lemma}\label{lem:block-moments}
For $x\sim\varphi_A^{*k}$, we have
\begin{equation}
  \E|x|=\frac{n(1-b^k)}2,
  \qquad
  \operatorname{Var}|x|\le\frac n4.
  \label{eq:block-moments}
\end{equation}
\end{lemma}

\begin{proof}
All expectations in this proof are with respect to $x\sim\varphi_A^{*k}$. Since $\varphi_A^{*k}$ is the density of the sum of $k$ independent uniform points of $A$,
\[
\E(-1)^{x_i}=\bigl(\E_{a\in A}(-1)^{a_i}\bigr)^k=b^k.
\]
Since $x_i=(1-(-1)^{x_i})/2$, we have $\E x_i=(1-b^k)/2$. Summing over $i$ gives the claimed mean of $|x|$.
For distinct $i,j$, the product structure of $A$ and \Cref{eq:pair-zero} give
\[
\E(-1)^{x_i+x_j}=\bigl(\E_{a\in A}(-1)^{a_i+a_j}\bigr)^k=
\begin{cases}
0 & \text{if $i,j$ are in the same block},\\
b^{2k} & \text{otherwise}.
\end{cases}
\]
In particular, $\E(-1)^{x_i+x_j}\le b^{2k}$. Using $n-2|x|=\sum_i(-1)^{x_i}$, we get
\begin{align*}
4\operatorname{Var}|x|
=n+\sum_{i\ne j}\E(-1)^{x_i+x_j}-n^2b^{2k} \le n.
\end{align*}
\end{proof}

The threshold in \Cref{eq:threshold-test} is $nb^k/4$ above the mean in \Cref{eq:block-moments}. Chebyshev's inequality gives
\begin{equation}
  \ip{f}{\varphi_A^{*k}}
  \ge1-\frac{4}{nb^{2k}}
  \ge1-\frac{\varepsilon}{2}.
  \label{eq:unsmoothed-test}
\end{equation}

\paragraph{The effect of convolution with $\varphi_W$.}\label{sec:smoothing}
Let $W\coloneqq a+V$ be an affine subspace, where $a\in\F_2^n$ and $V\le\F_2^n$ is linear. We now bound the probability that the same test accepts $x\sim\varphi_A^{*k}*\varphi_W$. All expectations below are with respect to this distribution.  
Let $e_i$ be the $i$th standard basis vector.
By the convolution identity for Fourier coefficients,
\begin{align}
\E(-1)^{x_i+x_j}
&=\widehat{\varphi_A^{*k}*\varphi_W}(e_i+e_j)\notag\\
&=\widehat{\varphi_A}(e_i+e_j)^k
\widehat{\varphi_W}(e_i+e_j)\notag\\
&=\widehat{\varphi_A}(e_i+e_j)^k
(-1)^{a\cdot(e_i+e_j)}
\1_{\{e_i+e_j\in V^\perp\}},
\label{eq:smoothed-pairs}
\end{align}
where the last equality follows from $W=a+V$ and
$\widehat{\varphi_V}(\gamma)=\1_{V^\perp}(\gamma)$.
For each fixed $i$, the vectors $e_i+e_j$ with $j\ne i$ are linearly independent, so at most $\codim V$ of them lie in $V^\perp$.
By the proof of \Cref{lem:block-moments}, $|\widehat{\varphi_A}(e_i+e_j)^k|\le b^{2k}$ for $i\ne j$. Hence at most $n\codim V$ off-diagonal terms in the second moment of $n-2|x|$ are nonzero, each of absolute value at most $b^{2k}$. Thus, uniformly in the translate $a$,
\[
  \E(n-2|x|)^2
  \le n+nb^{2k}\codim W.
\]
Since $f(x)=1$ implies $n-2|x|\ge nb^k/2$, Markov's inequality applied to $(n-2|x|)^2$ gives
\begin{equation}
  \ip{f}{\varphi_A^{*k}*\varphi_W}
  \le\frac{4}{nb^{2k}}+\frac{4\codim W}{n}
  \le\frac{\varepsilon}{2}+\frac{4\codim W}{n}.
  \label{eq:smoothed-test}
\end{equation}
Since $b=\Theta(m^{-1/2})$, our choice of $t$ gives
$t=O_{k,\varepsilon}(m^{k-1})$. Using $t=\log_2(1/\alpha)$,
we obtain
\[
n=mt=\Omega_{k,\varepsilon}
\left(\log^{k/(k-1)}(1/\alpha)\right).
\]
Choose $c=c(k,\varepsilon)>0$ sufficiently small so that 
\[
\codim W\le c\log^{k/(k-1)}(1/\alpha)\leq 
\frac{\varepsilon n}{8}.
\]
Then \Cref{eq:unsmoothed-test,eq:smoothed-test} give
\[
  \ip{f}{\varphi_A^{*k}}\ge1-\varepsilon,
  \qquad
  \ip{f}{\varphi_A^{*k}*\varphi_W}\le\varepsilon
\]
for every such affine subspace $W$. Letting odd $m\to\infty$ gives arbitrarily small $\alpha$ and proves \Cref{thm:obstruction}.

\paragraph{AI methodology.} The proofs were obtained through an extensive interaction with LLMs. The authors studied many different formulations and proofs and have significantly simplified and unified the arguments, resulting in the analytic framework presented here. LLMs were used  during the writing of the manuscript. 

\paragraph{Acknowledgments.} The authors thank the Simons Institute for the Theory of Computing at UC
Berkeley, where this work was partially conducted while they were participating in the program on Pseudorandomness and HDX.

\bibliographystyle{alpha}
\bibliography{ref}

\end{document}